\documentclass[11pt,a4paper]{article}
\usepackage[T1]{fontenc}
\usepackage{lmodern}
\usepackage[left=25mm,right=25mm,top=23mm,bottom=24mm]{geometry}
\usepackage{amsmath,amssymb,amsthm,booktabs}
\usepackage{tikz}
\usepackage[hidelinks]{hyperref}
\hypersetup{
  pdftitle={Smallest Three-Connected Disk-Fullerenes of Prescribed Boundary Length},
  pdfauthor={Zhe Zhang and Renwen Tian},
  pdfkeywords={disk-fullerene, cubic plane graph, face vector, planar degree set}
}
\newtheorem{theorem}{Theorem}
\newtheorem{lemma}[theorem]{Lemma}
\newtheorem{corollary}[theorem]{Corollary}
\theoremstyle{remark}
\newtheorem*{remark}{Remark}

\title{Smallest Three-Connected Disk-Fullerenes\\
  of Prescribed Boundary Length}
\author{Zhe Zhang\thanks{Corresponding author.}\\[3pt]
  {\small Independent Researcher}\\
  {\small Shanghai, China}\\
  {\small\href{mailto:zz940521@gmail.com}{\nolinkurl{zz940521@gmail.com}}}
  \and
  Renwen Tian\\[3pt]
  {\small School of Mathematical Sciences}\\
  {\small Beijing Normal University, Beijing, China}\\
  {\small\href{mailto:renwen.tian@mail.bnu.edu.cn}{\nolinkurl{renwen.tian@mail.bnu.edu.cn}}}}
\date{}

\makeatletter
\renewcommand{\@maketitle}{%
  \begingroup
  \centering
  {\LARGE\bfseries\@title\par}
  \vspace{1.35em}
  {\large\begin{tabular}[t]{c}\@author\end{tabular}\par}
  \endgroup
  \vspace{1.0em}}
\makeatother

\begin{document}
\maketitle
\begin{abstract}
We prove that for every \(h\ge12\), a simple convex \(3\)-polytope
with one \(h\)-gon and all other faces pentagons or hexagons has at
least six hexagons, and that exactly one combinatorial type attains
this bound. This settles the conjecture of Deza, Dutour Sikiri\'c and
Shtogrin that the smallest three-connected \(h\)-disk-fullerene is
unique and has \(2h+22\) vertices. In the extremal dual triangulation,
deleting the vertex of degree \(h\) leaves two fixed ends joined by
a zigzag strip of \(h-10\) triangles. For \(h=12,13\), deleting three
independent edges from the full dual gives connected planar graphs
of girth three with degree sets \(\{5,12\}\) and \(\{5,13\}\) on 25
and 26 vertices, respectively. These constructions improve two upper
bounds for planar biregular cages.
\end{abstract}


\section{Introduction}

For a simple convex \(3\)-polytope, let \(p_j\) denote the number of
\(j\)-gonal faces. Euler's relation
\[
                  \sum_{j\ge3}(6-j)p_j=12
\]
leaves \(p_6\) undetermined. Eberhard~\cite{eberhard} showed that every
finitely supported choice of nonnegative face counts \(p_j\), \(j\ne6\),
satisfying this relation can be realized for some \(p_6\).
For \(p_3=p_4=0\), Gr\"unbaum~\cite{grunbaum} showed that every
\(p_6\ge8\) is possible. We determine the least admissible \(p_6\)
when one face is an \(h\)-gon, \(h\ge12\), and all the others are
pentagons or hexagons. In this case Euler's relation fixes
\(p_5=h+6\), and we prove that \(p_6\) has minimum six, attained
by a unique combinatorial type.

\begin{figure}[htbp]
\centering
\begin{tikzpicture}[x=.20mm,y=-.20mm,line cap=round,line join=round,
  primal/.style={black,line width=.48pt},dual/.style={black,line width=.50pt},
  seam/.style={black,line width=1.05pt}]
\coordinate (p1) at (57.730,144.576);
\coordinate (p2) at (65.646,140.513);
\coordinate (p3) at (67.843,116.898);
\coordinate (p4) at (71.366,160.064);
\coordinate (p5) at (50.268,134.123);
\coordinate (p6) at (84.041,171.214);
\coordinate (p7) at (64.410,168.466);
\coordinate (p8) at (52.420,110.340);
\coordinate (p9) at (85.463,99.840);
\coordinate (p10) at (39.149,80.000);
\coordinate (p11) at (86.000,33.149);
\coordinate (p12) at (64.587,186.243);
\coordinate (p13) at (57.277,159.092);
\coordinate (p14) at (78.209,204.103);
\coordinate (p15) at (102.547,149.474);
\coordinate (p16) at (138.137,177.369);
\coordinate (p17) at (86.000,254.851);
\coordinate (p18) at (49.691,164.235);
\coordinate (p19) at (51.142,186.159);
\coordinate (p20) at (39.149,208.000);
\coordinate (p21) at (40.653,147.453);
\coordinate (p22) at (22.000,144.000);
\coordinate (p23) at (161.863,110.631);
\coordinate (p24) at (150.000,272.000);
\coordinate (p25) at (150.000,16.000);
\coordinate (p26) at (197.453,138.526);
\coordinate (p27) at (214.000,254.851);
\coordinate (p28) at (214.537,188.160);
\coordinate (p29) at (214.000,33.149);
\coordinate (p30) at (242.270,143.424);
\coordinate (p31) at (234.354,147.487);
\coordinate (p32) at (232.157,171.102);
\coordinate (p33) at (228.634,127.936);
\coordinate (p34) at (249.732,153.877);
\coordinate (p35) at (215.959,116.786);
\coordinate (p36) at (235.590,119.534);
\coordinate (p37) at (247.580,177.660);
\coordinate (p38) at (260.851,208.000);
\coordinate (p39) at (242.723,128.908);
\coordinate (p40) at (235.413,101.757);
\coordinate (p41) at (221.791,83.897);
\coordinate (p42) at (250.309,123.765);
\coordinate (p43) at (248.858,101.841);
\coordinate (p44) at (260.851,80.000);
\coordinate (p45) at (259.347,140.547);
\coordinate (p46) at (278.000,144.000);
\begin{scope}[xshift=-6.5mm]
  \coordinate (d1) at (360.490,234.510);
  \coordinate (d2) at (327.361,177.129);
  \coordinate (d3) at (375.284,195.629);
  \coordinate (d4) at (354.162,182.868);
  \coordinate (d5) at (417.871,267.639);
  \coordinate (d6) at (327.361,110.871);
  \coordinate (d7) at (345.330,149.903);
  \coordinate (d8) at (360.490,53.490);
  \coordinate (d9) at (355.415,121.479);
  \coordinate (d10) at (381.546,135.961);
  \coordinate (d11) at (417.871,20.361);
  \coordinate (d12) at (362.347,157.168);
  \coordinate (d13) at (541.510,53.490);
  \coordinate (d14) at (574.639,110.871);
  \coordinate (d15) at (526.716,92.371);
  \coordinate (d16) at (547.838,105.132);
  \coordinate (d17) at (484.129,20.361);
  \coordinate (d18) at (574.639,177.129);
  \coordinate (d19) at (556.670,138.097);
  \coordinate (d20) at (541.510,234.510);
  \coordinate (d21) at (546.585,166.521);
  \coordinate (d22) at (520.454,152.039);
  \coordinate (d23) at (484.129,267.639);
  \coordinate (d24) at (539.653,130.832);
  \node[anchor=north,font=\small] at (451,280) {\(D=T-w\)};
\end{scope}
\fill[black!23] (p2) -- (p3) -- (p9) -- (p15) -- (p6) -- (p4) -- cycle;
\fill[black!23] (p6) -- (p15) -- (p16) -- (p24) -- (p17) -- (p14) -- cycle;
\fill[black!23] (p15) -- (p9) -- (p11) -- (p25) -- (p23) -- (p16) -- cycle;
\fill[black!23] (p16) -- (p23) -- (p26) -- (p28) -- (p27) -- (p24) -- cycle;
\fill[black!23] (p23) -- (p26) -- (p35) -- (p41) -- (p29) -- (p25) -- cycle;
\fill[black!23] (p31) -- (p32) -- (p28) -- (p26) -- (p35) -- (p33) -- cycle;
\draw[primal] (p1)--(p2) (p3)--(p2) (p4)--(p2) (p5)--(p1) (p6)--(p4) (p7)--(p4);
\draw[primal] (p8)--(p3) (p9)--(p3) (p10)--(p8) (p11)--(p9) (p12)--(p7) (p13)--(p7);
\draw[primal] (p14)--(p6) (p15)--(p6) (p16)--(p15) (p9)--(p15) (p17)--(p14) (p1)--(p13);
\draw[primal] (p18)--(p13) (p14)--(p12) (p19)--(p12) (p20)--(p19) (p19)--(p18) (p21)--(p18);
\draw[primal] (p22)--(p21) (p21)--(p5) (p8)--(p5) (p23)--(p16) (p24)--(p16) (p20)--(p17);
\draw[primal] (p24)--(p17) (p22)--(p20) (p10)--(p22) (p11)--(p10) (p25)--(p11) (p25)--(p23);
\draw[primal] (p26)--(p23) (p27)--(p24) (p28)--(p26) (p29)--(p25) (p30)--(p31) (p32)--(p31);
\draw[primal] (p33)--(p31) (p34)--(p30) (p35)--(p33) (p36)--(p33) (p37)--(p32) (p28)--(p32);
\draw[primal] (p38)--(p37) (p27)--(p28) (p39)--(p36) (p40)--(p36) (p41)--(p35) (p26)--(p35);
\draw[primal] (p29)--(p41) (p42)--(p39) (p30)--(p39) (p41)--(p40) (p43)--(p40) (p44)--(p43);
\draw[primal] (p43)--(p42) (p45)--(p42) (p46)--(p45) (p37)--(p34) (p45)--(p34) (p44)--(p29);
\draw[primal] (p46)--(p44) (p38)--(p46) (p27)--(p38);
\foreach \i in {1,...,46} \fill (p\i) circle[radius=.32mm];
\draw[dual] (d1)--(d2) (d1)--(d3) (d1)--(d4) (d1)--(d5) (d2)--(d6) (d2)--(d4);
\draw[dual] (d2)--(d7) (d6)--(d8) (d6)--(d7) (d6)--(d9) (d8)--(d10) (d8)--(d9);
\draw[dual] (d8)--(d11) (d12)--(d10) (d12)--(d3) (d12)--(d4) (d12)--(d7) (d12)--(d9);
\draw[dual] (d10)--(d3) (d10)--(d9) (d10)--(d11) (d10)--(d5) (d3)--(d4) (d3)--(d5);
\draw[dual] (d4)--(d7) (d7)--(d9) (d13)--(d14) (d13)--(d15) (d13)--(d16) (d13)--(d17);
\draw[dual] (d14)--(d18) (d14)--(d16) (d14)--(d19) (d18)--(d20) (d18)--(d19) (d18)--(d21);
\draw[dual] (d20)--(d22) (d20)--(d21) (d20)--(d23) (d24)--(d22) (d24)--(d15) (d24)--(d16);
\draw[dual] (d24)--(d19) (d24)--(d21) (d22)--(d15) (d22)--(d21) (d22)--(d23) (d22)--(d17);
\draw[dual] (d15)--(d16) (d15)--(d17) (d16)--(d19) (d19)--(d21) (d23)--(d5) (d17)--(d11);
\draw[seam] (d23)--(d17) (d23)--(d11) (d11)--(d5);
\foreach \i in {1,2,3,4,6,7,8,9,12,13,14,15,16,18,19,20,21,24}
  \fill (d\i) circle[radius=.46mm];
\foreach \i in {5,10,11,17,22,23}
  \filldraw[fill=white,draw=black,line width=.65pt] (d\i) circle[radius=.80mm];
\node[anchor=north,font=\small] at (150,280) {\(G\)};
\end{tikzpicture}
\caption{The extremal \(12\)-disk-fullerene \(G\) and its dual disk
\(D\). The six shaded hexagons of \(G\) correspond to the six open
vertices on the right, which have degree six in the full dual \(T\).
The graph \(G\) has 46 vertices and 18 pentagons.
The three heavy chords cut \(D\) into two hexagonal ends and a strip
of two triangles.}
\label{fig:first}
\end{figure}
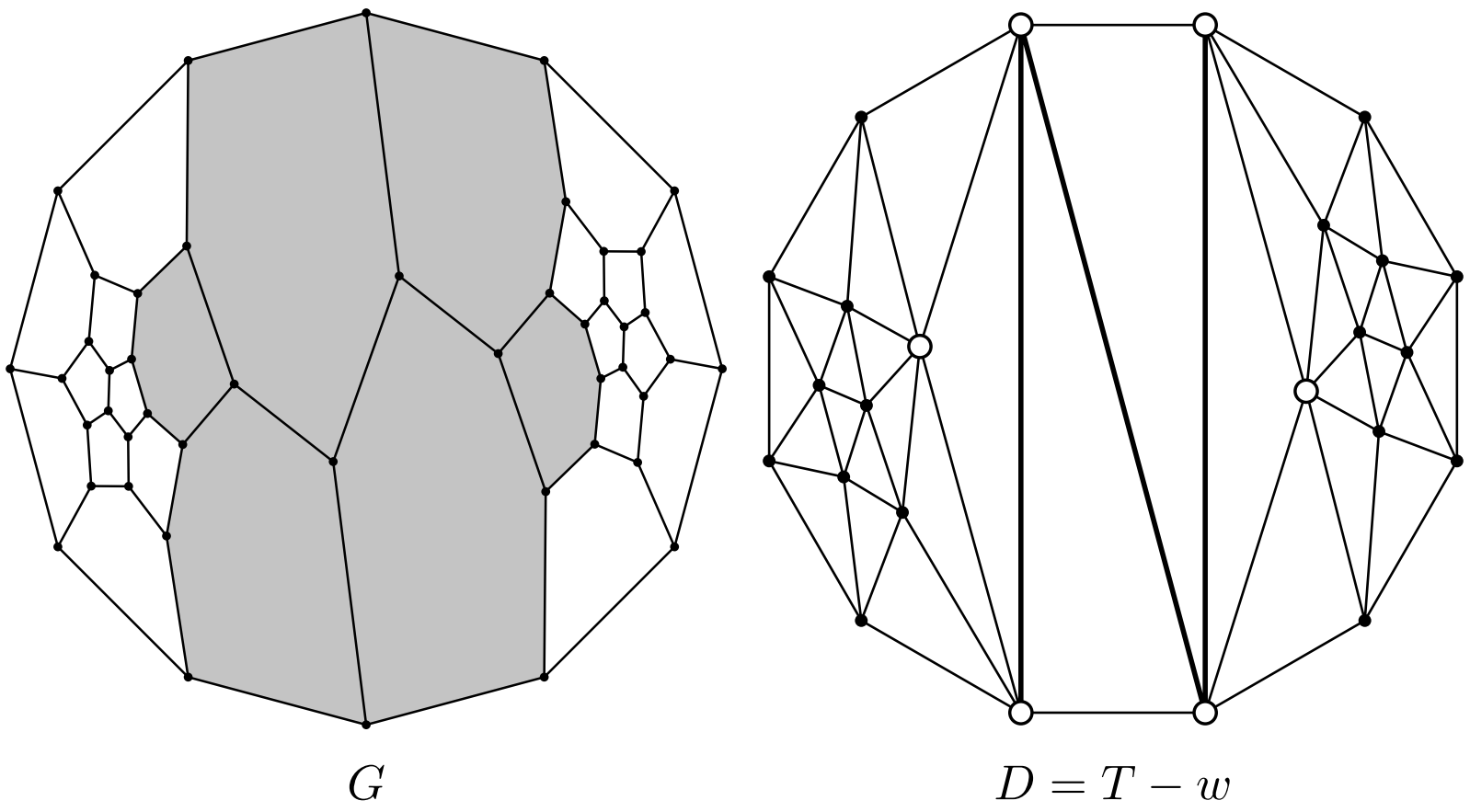

By Steinitz's theorem~\cite[Theorem~4.1]{ziegler} we may work with
three-connected cubic plane graphs, drawing the \(h\)-gon as the
outer face. Deza, Dutour Sikiri\'c and Shtogrin~\cite{dds-disks}
call a two-connected cubic plane graph an \emph{\(h\)-disk-fullerene}
if its outer boundary is a cycle of length \(h\ge3\) and its inner
faces are pentagons or hexagons.
For \(h=12\), the smallest such graph has 44 vertices and five
hexagons, whereas imposing three-connectivity raises these numbers
to 46 and six~\cite[Theorem~1 and Table~4]{dds-disks}
(Figure~\ref{fig:first}).

Brinkmann and Van den Eynde~\cite{short-patches} showed that a
spiral patch minimizes the boundary length among patches with
\(p\) pentagons and \(q\) hexagons when \(p\le6\). Here the boundary
code is \(3^h\) in the notation of Bonsma and Breuer~\cite{bonsma-breuer},
since every boundary vertex has degree three. The identity of Bornh\"oft,
Brinkmann and Greinus~\cite[Lemma~1, p.~519]{bbg} yields \(h+6\)
pentagons, beyond the range of the spiral result. With \(s\)
hexagons the order is \(2(h+s+5)\), so it suffices to minimize \(s\).

Deza, Dutour Sikiri\'c and Shtogrin~\cite[p.~667]{dds-disks}
constructed a three-connected \(h\)-disk-fullerene with six hexagons
for each \(h\ge12\) and conjectured that it is the unique minimizer. Their general lower bound for \(h\ge7\) was
two hexagons~\cite[Proposition~5]{dds-disks}. Deza~\cite[slides~97--98]{deza-tianjin}
later stated the conjectured minimum for \(h\ge12\) and the proposed
pentatube structure for \(h\ge13\).

The enumeration in~\cite[p.~686 and Table~4]{dds-disks} gave a
unique minimizer with six hexagons for each \(12\le h\le21\).
For \(h=22,23\), the three-connected lists archived by
Dutour Sikiri\'c~\cite{nanodisk-data} each contain one example with
six hexagons. We prove the conjecture for all \(h\ge12\).

\begin{theorem}\label{thm:main}
Let \(h\ge12\) be an integer. Every three-connected \(h\)-disk-fullerene
has at least six hexagons. Up to isomorphism, exactly one attains the
bound. It has \(h+6\) pentagons and \(2h+22\) vertices.
\end{theorem}

Removing the vertex of degree \(h\) from the dual triangulation
leaves a disk with exactly \(6+s\) interior vertices, regardless of
the boundary length. For \(s\le6\) we show that
its boundary has a chord. Cutting along all chords yields at least
two end regions, each with at least six interior vertices. Hence
\(6+s\ge12\), with equality only if two ends contain all the
interior vertices. Each end then consists of a pentagonal wheel inside
a hexagonal boundary, and the degree bounds determine the strip
joining them.

The threshold \(h=12\) occurs in both parts of the proof. For
\(h>12\), a perimeter count rules out a chordless disk with at most
twelve interior vertices. At \(h=12\) it leaves only two wheels joined
by a bridge, whose endpoints would have degree at least eight.
In the construction, \(h=12\) gives the shortest possible strip,
as two triangles are needed to join the ends without exceeding
degree six at a chord endpoint.

The extremal triangulations also give small planar graphs with
degree set \(\{5,m\}\) (Corollary~\ref{cor:degrees}). For \(m=12,13\),
deleting a matching of three edges in the dual with \(h=m\) improves
the upper bounds for planar biregular cages of girth three
in~\cite[Theorem~13]{cages} from 26 and 28 to 25 and 26, respectively.
For \(m\ge14\), deleting four edges in the dual with \(h=m+2\)
recovers the bound \(m+15\).

\section{The dual disk}\label{sec:dual}

Let \(G\) be a three-connected \(h\)-disk-fullerene with \(s\) hexagons,
where \(h\ge12\). Since the outer face is the only \(h\)-gon,
Whitney's embedding theorem~\cite{whitney} identifies graph
isomorphism with isomorphism of the plane maps, allowing reflections.

Since \(G\) is cubic and has no edge cut of size one or two, its
spherical dual \(T\) is a simple triangulation. The vertex \(w\)
dual to the outer face has degree \(h\), and every other vertex has
degree five or six. Conversely, any simple sphere
triangulation with these degrees gives a three-connected
\(h\)-disk-fullerene by duality. Indeed, a simple sphere triangulation
on at least four vertices is three-connected, and duality preserves
three-connectivity~\cite{whitney}.

Euler's formula for \(T\) gives
\(\sum_{v\in V(T)}(6-\deg_T(v))=12\), so \(T\) has \(h+6\) vertices of
degree five. In particular, the order of \(G\), the number of faces of
\(T\), is
\begin{equation}\label{eq:order}
 |V(G)|=2|V(T)|-4=2(h+s+5).
\end{equation}

Let \(D\) be the triangulated disk obtained by removing \(w\) and its
incident edges and faces. Its boundary \(C\) is the simple cycle of the
\(h\) neighbors of \(w\) in their cyclic order. The number of vertices
strictly inside \(C\) is
\begin{equation}\label{eq:interior}
 t=|V(T)|-1-h=6+s.
\end{equation}
A \emph{chord} of \(C\) is an edge of \(D\) joining nonconsecutive
vertices of \(C\). Equivalently, \(xy\) is a chord precisely when
\(wxy\) is a separating triangle of \(T\).

Without a bound on \(s\), the cycle \(C\) can be chordless.
Erokhovets~\cite[Construction~1, p.~12]{erokhovets} constructs
Pogorelov polytopes with prescribed face counts \(p_j\) for \(j\ge7\).
Set \(p_h=1\) and \(p_j=0\) for \(j\ge7\), \(j\ne h\). A separating
triangle in the dual would correspond to three pairwise adjacent
facets with no common vertex, a 3-belt, which a Pogorelov polytope
cannot have. For \(s\le6\), Lemma~\ref{lem:has-chord} below
guarantees a separating triangle through \(w\).

\section{The interior of a chordless disk}\label{sec:core}

We embed each disk in the plane with its boundary on the outer face.
The \emph{outer walk} of a connected plane graph follows the boundary
of its outer face, traversing each bridge on that boundary twice.

\begin{lemma}\label{lem:core}
Let \(P\) be a simple triangulated disk with chordless boundary and at
least one interior vertex. The graph \(J\) induced by its interior vertices
is connected, and each of its bounded faces is a triangle. For any cycle
in \(J\), the subgraph on and inside the cycle belongs to a single block.
\end{lemma}

\begin{proof}
A triangular face of \(P\) with all three vertices on the boundary
would use a chord or fill the disk. Thus every triangular face has an interior
vertex, and two such faces sharing an edge have an interior vertex in
common, since their shared edge cannot join two boundary vertices.
The triangular faces are connected by chains of edge-sharing faces,
so all their interior vertices belong to one component of \(J\).

Every bounded face of \(J\) lies inside a cycle of \(J\). The disk
enclosed by any such cycle is triangulated by \(P\) and lies entirely
in \(J\), since all its vertices are interior to \(P\) and \(J\) is
induced. This proves the assertion about bounded faces. Moreover,
within the enclosed disk the neighbors of a vertex \(v\) are joined
in order by a path or a cycle, according as \(v\) is on the boundary
or in the interior. Any path through \(v\) can therefore be rerouted
after \(v\) is deleted, so the disk is 2-connected and lies in a
single block.
\end{proof}

\begin{lemma}\label{lem:has-chord}
If \(h\ge12\) and \(s\le6\), the boundary \(C\) of \(D\) has a chord.
\end{lemma}

\begin{proof}
Suppose \(C\) is chordless, and let \(J\) be the graph induced by the
\(t=6+s\le12\) vertices inside \(C\). We shall see that each vertex of \(C\)
contributes at least one edge-side to the outer walk of \(J\),
whereas each leaf block encloses a vertex off the walk. Since
\(h\ge t\), this forces the walk to revisit cut vertices.

For \(x\in C\), the number of interior neighbors is
\(k_x=\deg_T(x)-3\ge2\), since \(x\) is also adjacent to \(w\) and
its two neighbors on \(C\). If three consecutive neighbors \(a,b,c\)
of an interior vertex \(u\) all lay on \(C\), the edges \(ab,bc\)
would lie on \(C\) by chordlessness. The faces \(uab,ubc\) would
then fill the angle of the disk at \(b\), leaving \(u\) as its only
interior neighbor. Thus every run of boundary neighbors around
\(u\) has length at most two. In particular \(\delta(J)\ge2\),
since a vertex with at most one neighbor in \(J\) would have at
least four consecutive neighbors on \(C\).

\begin{samepage}
Let \(L\) be the length of the outer walk of \(J\), and let \(s_C\)
count the vertices of \(C\) of degree six in \(T\). At \(x\in C\)
the \(k_x\) interior neighbors in cyclic order trace a path whose
\(k_x-1\) edges each contribute one side to the walk. Conversely, the triangle
of \(D\) on each side counted by the walk has its third vertex on
\(C\), as otherwise it would be a bounded face of \(J\). Thus
\begin{equation}\label{eq:outer-walk}
 L=\sum_{x\in C}(k_x-1)=h+s_C.
\end{equation}
\end{samepage}

Let \(B\) be a leaf block of \(J\), taking \(B=J\) if \(J\) is
2-connected. Since \(\delta(J)\ge2\), \(B\) cannot be a bridge and
thus has an outer cycle. If all its vertices lay on this cycle,
\(B\) would be a triangulated polygon by Lemma~\ref{lem:core}.
Every triangulated polygon has at least two \emph{ears}, vertices
of degree two. For a polygon with a diagonal they correspond to
leaves of the tree of triangles joined across diagonals, and a
triangle itself has three ears.

Choose an ear that is not a cut vertex of \(J\). Its two edges in
\(J\) bound a triangle on one side, so its remaining neighbors form
a single run on \(C\). This gives degree at most four in \(D\),
a contradiction. The outer cycle of \(B\) must therefore enclose
a vertex. All five or more of its neighbors lie in \(B\) by
Lemma~\ref{lem:core}, and hence \(|V(B)|\ge6\).

If \(J\) is 2-connected, its outer cycle has length at most \(t-1\le11\),
whereas \eqref{eq:outer-walk} gives \(L\ge h\ge12\). Thus \(J\) has at
least two leaf blocks. Three such blocks would contain at least fifteen
vertices besides their attachment vertices, contradicting \(t\le12\).
The block-cut tree therefore has exactly two leaves and is a path.
By Lemma~\ref{lem:core}, each leaf block lies in the outer face of the
other apart from any shared cut vertex.

If the leaf blocks meet, they are the only blocks, since their common
cut vertex joins them in the block-cut path. Their orders sum to \(t+1\),
and each outer cycle encloses at least one vertex. The two cycles
together give \(L\le(t+1)-2\le11\), contradicting \(L\ge h\).

If the leaf blocks are disjoint, their orders sum to at least
twelve. Thus \(t=12\) and each has six vertices. They exhaust
\(V(J)\), so their two cut vertices must be joined by a bridge.
The outer cycles have length at most five each, and counting the
bridge twice gives \(L\le5+2+5=12\). By~\eqref{eq:outer-walk},
\(h=L=12\) and \(s_C=0\). Both outer cycles are pentagons, each
joined to the single enclosed vertex of degree five.

At either endpoint \(u\) of the bridge the outer walk uses four edge-sides,
one on each incident rim edge and two on the bridge. Since \(s_C=0\),
each vertex of \(C\) contributes exactly one edge-side in
\eqref{eq:outer-walk}. Thus \(u\) has four distinct neighbors on
\(C\) in addition to its four neighbors in \(J\), contradicting
\(\deg_T(u)\le6\).
\end{proof}

\section{Cutting along the boundary chords}\label{sec:ends}

Cutting \(D\) along all chords of \(C\) gives a family of regions
whose adjacency graph, with one edge for each shared chord, is a
tree because each cut splits one region in two. We call this the
\emph{dissection tree}. Every region has its boundary vertices on
\(C\), and its boundary is chordless since any diagonal would itself
have been cut.

A leaf of the tree corresponds to an \emph{end region}, bounded by
one chord \(xy\) and an arc of \(C\). The open arc is nonempty,
and only \(x\) and \(y\) can have neighbors elsewhere in \(D\).

Let \(R\) be an end region with chord \(xy\), and let \(K\) be the graph
induced by the interior vertices of \(R\). The ear argument of
Lemma~\ref{lem:has-chord} still applies, except that the vertex
opposite \(xy\) in \(R\) may now have three consecutive boundary
neighbors. If all vertices of \(K\) lay on its outer face, at least
two of them would need such a run.

\begin{lemma}\label{lem:end}
Some vertex of \(K\) lies strictly inside a cycle of \(K\).
In particular, \(R\) has at least six interior vertices.
\end{lemma}
\begin{proof}
\begin{samepage}
At a vertex on the open \(xy\)-arc, the only neighbors outside \(K\) are
\(w\) and the two adjacent vertices of \(C\), since \(R\) has no boundary
chord in its interior. Each such vertex therefore has at least two
neighbors in \(K\). The arc is nonempty, so \(|V(K)|\ge2\).
By Lemma~\ref{lem:core}, \(K\) is connected and its bounded faces are
triangles. Each boundary edge of \(R\) lies on a triangle in \(R\) with
third vertex in \(K\), since a face with three boundary vertices would
use a chord or fill the disk.\par
\end{samepage}

Let \(z\) be the third vertex of the triangle on \(xy\) in \(R\).
If \(a,b,c\) occur consecutively around \(u\in K\) and all lie on the
boundary of \(R\), the same angle argument as in Lemma~\ref{lem:has-chord}
shows that \(u\) is the only neighbor of \(b\) in \(K\).
Thus \(b\) must be \(x\) or \(y\). Both are adjacent to \(z\), so \(u=z\).

Suppose every vertex of \(K\) lies on its outer face. In a leaf
block that is a bridge, the endpoint of degree one in \(K\) has at
least four consecutive boundary neighbors. A 2-connected leaf block
is a triangulated polygon, and an ear distinct from its cut vertex
has at least three consecutive boundary neighbors, as in the proof
of Lemma~\ref{lem:has-chord}. Thus two leaf blocks would require
two distinct vertices with such runs. The same holds for a single
block, by considering both endpoints of an edge or two ears of a
polygon. Both conclusions contradict the fact that only \(z\)
can have such a run.

Some vertex of \(K\) is therefore enclosed by a cycle of \(K\). It has at
least five neighbors in \(T\), all inside or on that cycle.
\end{proof}

When we reassemble the disk along a chord \(xy\), the two sides
of the separating triangle \(wxy\) must share the neighbors of \(x\)
other than \(w\) and \(y\). We call the number of neighbors of \(x\)
strictly on a given side its \emph{load} on that side. The two loads
sum to \(\deg_T(x)-2\), which is three or four. The same holds at \(y\).

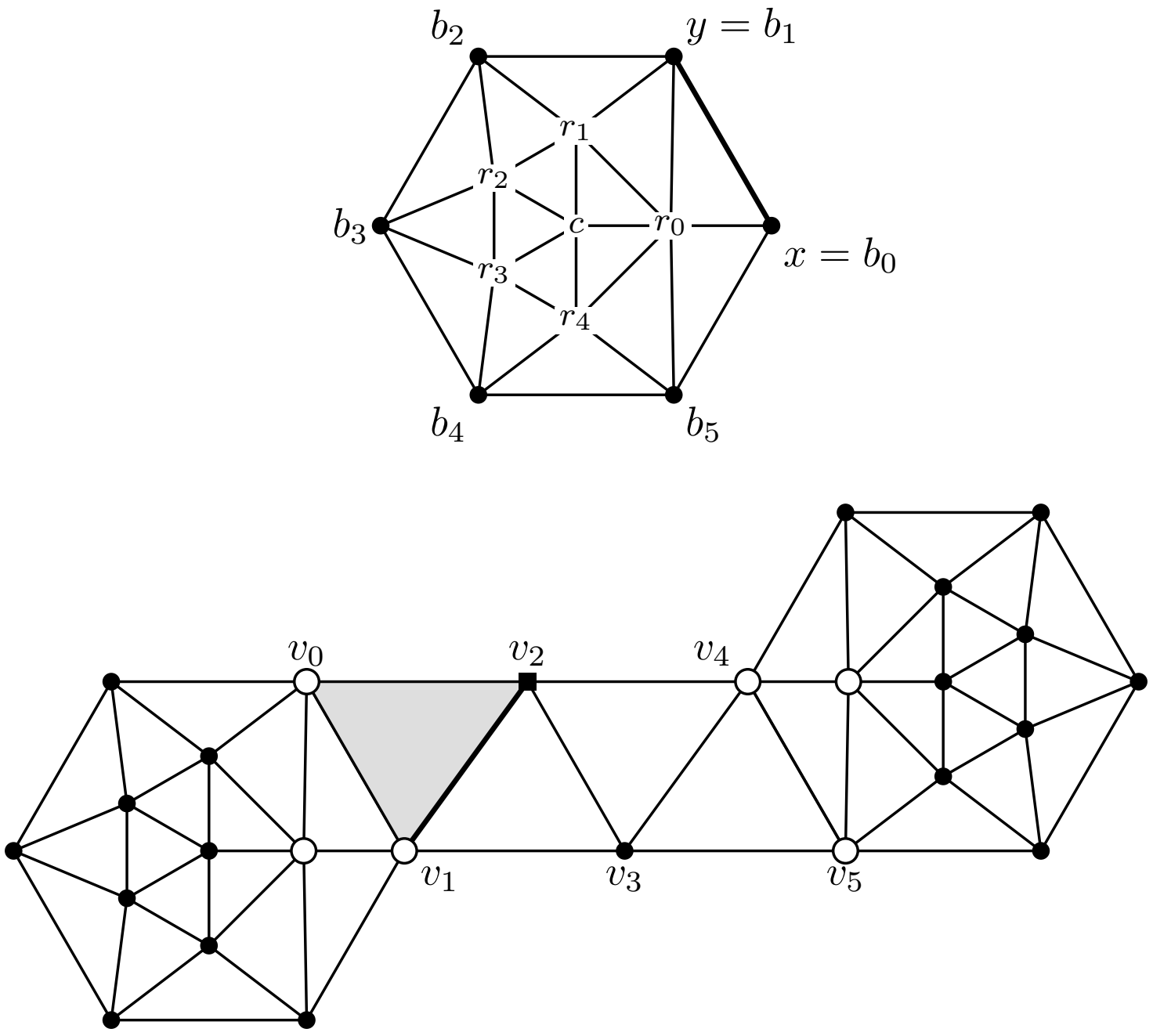
\begin{figure}[!htbp]
\centering
\begin{tikzpicture}[line cap=round,line join=round,line width=.65pt,
  marked/.style={line width=1.25pt},
  dot/.style={circle,fill=black,inner sep=1.5pt},
  six/.style={circle,draw,fill=white,inner sep=2.1pt},
  new vertex/.style={rectangle,fill=black,minimum size=4.25pt,inner sep=0pt},
  index/.style={fill=white,font=\scriptsize,inner sep=1pt},
  tag/.style={font=\small,inner sep=2.5pt}]
  \newcommand{\drawenddisk}[1]{%
    \foreach \i in {0,...,5}
      \coordinate (#1b\i) at ({60*\i}:1.65);
    \foreach \i/\ang in {0/0,1/90,2/150,3/210,4/270}
      \coordinate (#1r\i) at (\ang:.80);
    \coordinate (#1c) at (0,0);
    \draw (#1b0)--(#1b1)--(#1b2)--(#1b3)--(#1b4)--(#1b5)--cycle
          (#1r0)--(#1r1)--(#1r2)--(#1r3)--(#1r4)--cycle;
    \foreach \i in {0,...,4} \draw (#1c)--(#1r\i);
    \foreach \i/\j in {0/5,0/0,0/1,1/1,1/2,2/2,2/3,3/3,3/4,4/4,4/5}
      \draw (#1r\i)--(#1b\j);}

  \drawenddisk{A}
  \draw[marked] (Ab0)--(Ab1);
  \node[index] at (Ac) {\(c\)};
  \foreach \i in {0,...,4} \node[index] at (Ar\i) {\(r_{\i}\)};
  \foreach \i in {0,...,5} \node[dot] at (Ab\i) {};
  \node[tag,below right] at (Ab0) {\(x=b_0\)};
  \node[tag,above right] at (Ab1) {\(y=b_1\)};
  \foreach \i/\pos in {2/above left,3/left,4/below left,5/below right}
    \node[tag,\pos] at (Ab\i) {\(b_{\i}\)};

  \begin{scope}[shift={(-3.10,-5.28)}]
    \drawenddisk{L}
    \begin{scope}[shift={(6.20,{1.65*sin(60)})},rotate=180]
      \drawenddisk{R}
    \end{scope}
    \coordinate (v0) at (Lb1);
    \coordinate (v1) at (Lb0);
    \coordinate (v2) at (2.69,{1.65*sin(60)});
    \coordinate (v3) at (3.51,0);
    \coordinate (v4) at (Rb0);
    \coordinate (v5) at (Rb1);
    \fill[black!13] (v0)--(v1)--(v2)--cycle;
    \draw (v0)--(v1)--(v2)--(v3)--(v4)--(v5)
          (v0)--(v2)--(v4) (v1)--(v3)--(v5);
    \draw[marked] (v1)--(v2);
    \foreach \endtag in {L,R}{
      \foreach \vertex in {c,r1,r2,r3,r4,b2,b3,b4,b5}
        \node[dot] at (\endtag\vertex) {};
      \foreach \vertex in {r0,b0,b1}
        \node[six] at (\endtag\vertex) {};}
    \node[new vertex] at (v2) {};
    \node[dot] at (v3) {};
    \foreach \i/\pos in {0/above,1/below right,2/above,3/below,4/above left,5/below}
      \node[tag,\pos=1pt] at (v\i) {\(v_{\i}\)};
  \end{scope}
\end{tikzpicture}
\caption{The marked end (top) and the dual disk for \(h=14\) (bottom).
The first strip triangle, \((v_0,v_1,v_2)=(y,x,z)\), is shaded.
The square marks its new vertex \(z\) and the heavy edge is the
next chord \(xz\). The six open circles have degree six in \(T\).}
\label{fig:end}
\end{figure}

\begin{lemma}\label{lem:cap}
If \(R\) has six interior vertices, its boundary is a hexagon and \(K\)
is a wheel with a pentagonal rim. The loads at \(x,y\) are \(2,3\) in some
order. Up to reflection, there is a unique such disk with marked edge \(xy\).
\end{lemma}
\begin{proof}
By Lemma~\ref{lem:end}, some vertex \(u\) lies strictly inside a cycle
of \(K\). All five other vertices of \(K\) are neighbors of \(u\)
and form a cycle in their order around it. Thus \(K\) contains a
spanning wheel and is 2-connected. Let \(Q\) be its outer cycle.
Any second vertex inside \(Q\) would likewise have to be adjacent
to every vertex of \(Q\). But the spokes from \(u\) to \(Q\)
divide the disk into sectors, and a vertex in one sector can be
adjacent to at most its two bounding vertices on \(Q\). It follows
that \(Q\) is a pentagon. The five spokes triangulate it, so \(K\)
is exactly the wheel.

Each rim vertex has three neighbors in \(K\). Its remaining neighbors
form a single run of length two or three on the boundary of \(R\),
and by the proof of Lemma~\ref{lem:end} only the vertex opposite \(xy\) can have
a run of length three. The five runs trace five boundary arcs.
Consecutive arcs meet at the third vertex of the triangle outside
the corresponding rim edge. Since each boundary edge belongs to
exactly one such arc, the arcs partition the boundary in cyclic order
and have five distinct junctions.

If every run had length two, the boundary would be a pentagon with
two wheel neighbors at each vertex. Both \(x\) and \(y\) would have
load three on the \(R\) side, counting also their respective neighbors
on the open \(xy\)-arc. Each could then have at most one neighbor
on the other side of \(wxy\). The face on \(xy\) there supplies
a common neighbor \(v\), so the faces on \(wx\) and \(wy\) there
must also contain \(v\). The three faces \(vxy,vwx,vwy\) exhaust
the link of \(v\), contrary to \(\deg_T(v)\ge5\).

Thus one arc has two edges and the other four have one each. The
boundary is a hexagon, and the middle vertex of the two-edge arc
has only one wheel neighbor. It must be \(x\) or \(y\), since every
vertex of the open \(xy\)-arc has at least two wheel neighbors.
The other endpoint has two, so the loads are two and three.

This also determines the marked disk. Place one boundary vertex
opposite each rim edge and join it to both endpoints. Join these
five vertices in cyclic order, subdivide one edge of the resulting
pentagon, and join the subdivision vertex to the common rim neighbor
of the ends of that edge. Rotations identify all choices of the edge
to subdivide, and a reflection interchanges the two possible marks
at the subdivision vertex (Figure~\ref{fig:end}).
\end{proof}

\section{The extremal strip}\label{sec:strip}

For \(s\le6\), Lemma~\ref{lem:has-chord} ensures that the dissection
tree has at least two leaves. Since the corresponding end regions
have disjoint interiors, Lemma~\ref{lem:end} and~\eqref{eq:interior}
give
\[
                  12\le t=6+s\le12.
\]
Hence \(s=6\), and two ends with six interior vertices each account
for all \(t\) vertices. The dissection tree has just two leaves and
is therefore a path. Every intervening region is a triangle, since
it has neither an interior vertex nor a diagonal. Two of its
edges are shared chords and the third lies on \(C\).

\subsection{Following the strip}
Starting at one end of the dissection path, count each vertex of
\(C\) when it first appears. The first end accounts for six vertices
by Lemma~\ref{lem:cap}. Crossing a triangle \(xyz\) from chord \(xy\)
to chord \(xz\) adds just \(z\), since the part already traversed
meets \(C\) along one \(xy\)-arc and \(z\) lies inside the other.
The last end adds four more vertices beyond its marked edge, so
there are \(k=h-10\ge2\) strip triangles.

The two degree bounds explain the zigzag in Figure~\ref{fig:end}.
Successive triangles in a fan increase the load at its center,
whereas a newly introduced vertex must remain on the next chord,
if there is one, to attain degree at least five.

Let \(a,b\) be the loads at \(x,y\) on the side already traversed.
Passing from \(xy\) to \(xz\) changes the loads to \((a+1,1)\),
since \(y\) is an additional neighbor of \(x\) and \(xy\) separates
\(z\) from all earlier vertices other than \(x,y\). As \(yz\)
lies on \(C\), the neighbors of \(y\) are its \(b\) earlier neighbors
and \(x,z,w\), so \(\deg_T(y)=b+3\). At \(x\) we count \(a+1\)
neighbors on the traversed side, \(z,w\) and at least one neighbor
on the remaining open \(xz\)-arc. Hence \(\deg_T(x)\ge a+4\).
Since \(\deg_T(x)\le6\) and \(5\le\deg_T(y)\le6\), it follows that
\begin{equation}\label{eq:transition}
       a\le2 \qquad\text{and}\qquad b\in\{2,3\}.
\end{equation}

Label the endpoints of the first chord \(v_0,v_1\) in order of loads
\(3,2\), and the new vertices \(v_2,\ldots,v_{k+1}\) as they appear.
The bound on \(a\) in~\eqref{eq:transition} forces the first triangle to retain \(v_1\), giving
loads \((3,1)\) at \((v_1,v_2)\). Since the departing endpoint must
have load at least two, the second triangle retains \(v_2\), giving
\((2,1)\) at \((v_2,v_3)\). The same rule now reproduces \((2,1)\)
at each step. Thus the strip consists of the triangles
\(v_i v_{i+1}v_{i+2}\), \(0\le i<k\), with the edges \(v_iv_{i+2}\)
forming two boundary paths, one for each parity of \(i\).

At the last chord \(v_kv_{k+1}\), the strip contributes loads
\((2,1)\). A load of three from the second end at \(v_k\) would
give \(\deg_T(v_k)=2+2+3=7\), so its loads must be \((2,3)\)
in that order. This determines the attachment uniquely. Once the
strip is oriented, its boundary and that of the second end must
traverse the shared chord in opposite directions, and the loads
distinguish its endpoints.

\subsection{Construction and symmetry}
\begin{proof}[Completion of the proof of Theorem~\ref{thm:main}]
For \(k=h-10\) take the \(k\) triangles \(v_iv_{i+1}v_{i+2}\) just
described. Attach a copy of the marked end of Lemma~\ref{lem:cap} to
each end of the strip, with loads \((3,2)\) at \((v_0,v_1)\) and
\((2,3)\) at \((v_k,v_{k+1})\). Each new piece meets the preceding
disk in a single boundary edge. The resulting disk is simple and has
boundary length \(h\). Cone its boundary to a new vertex \(w\) to obtain
a simple sphere triangulation.

In each end the rim vertex opposite the marked edge has degree
six. The other five interior vertices and the four boundary vertices
off that edge have degree five. Along the strip, \(v_0,v_1\) leave
their respective chords with load three and \(v_i\), \(2\le i<k\),
with load two, giving degrees six and five respectively. The last
two vertices \(v_k,v_{k+1}\) both have degree six by the choice of
attachment. Since \(k\ge2\), the four strip vertices of degree six
are distinct. Together with the two rim vertices they give exactly
six hexagons in the dual, which has \(2h+22\) vertices
by~\eqref{eq:order}. The preceding analysis determines both ends,
the strip and the attachments up to reflection, proving uniqueness.
\end{proof}

\begin{remark}
At \(h=12\) the second triangle changes the loads from \((3,1)\)
to \((2,1)\), allowing the final attachment. At \(h=11\) there
would be just one triangle between these ends, and even the smaller
end load paired with the strip load three would give degree
\(2+3+2=7\). The minimum for three-connected \(11\)-disk-fullerenes
is eight hexagons~\cite[Table~1]{dds-disks}.
\end{remark}

For \(h=12\) the construction recovers the graph recorded
in~\cite[p.~686 and Table~4]{dds-disks}. For \(h\ge13\) the
\(h\)-pentatube of Deza, Dutour Sikiri\'c and Shtogrin~\cite{dds-spheres}
has six hexagons and is therefore the unique minimizer. Its known
symmetry type follows directly from the strip description.

\begin{corollary}
For each \(h\ge12\), the extremal map has exactly one nonidentity
automorphism. It is a half-turn for even \(h\) and a reflection for odd \(h\).
\end{corollary}
\begin{proof}
Since \(w\) is the unique vertex of degree \(h\), every automorphism
fixes \(w\) and preserves \(C\), its chords and the pair of ends of the
dissection path. An automorphism that preserves the first end fixes the
two endpoints of its marked edge individually, since their loads differ.
It must then fix the third vertex of the triangle on that side of the
edge. Applying the same argument across shared edges shows that it
fixes every vertex of \(D\).

The reversal \(v_i\mapsto v_{k+1-i}\) preserves the strip triangles
and matches the marked ends by their loads. The unique gluing along
each marked edge extends this reversal to the whole disk. Since the
subgroup fixing the first end is trivial, this is the only nonidentity
automorphism. For even \(k\) it exchanges both the endpoints and the
sides of the middle chord, preserving orientation. For odd \(k\) it
transposes two vertices of the middle triangle and reverses orientation.
Since \(k=h-10\), these give symmetry types \(C_2\) and \(C_s\),
respectively.
\end{proof}

\begin{remark}
Under orientation-preserving isomorphism, the convention used by
Engel and Smillie~\cite{engel-smillie} for ordinary fullerenes,
the extremal disk gives two classes for even \(h\) and one for odd
\(h\), since only in the latter case does a reflection identify the
two orientations.
\end{remark}

\subsection{Pairing the six vertices}\label{sec:pair}

Kapoor, Polimeni and Wall~\cite[Theorem~4]{kpw} studied the least
order of a planar graph with a prescribed degree set. For
\(\{5,m\}\), \(m\ge12\), it suffices to consider a component
containing a vertex of degree \(m\). Its average degree is less
than six, so it also contains a vertex of degree five. Its minimum
degree forces a triangle, since a triangle-free planar graph has
average degree less than four. The minimum order is therefore that
of a planar \((\{5,m\};3)\)-cage~\cite[Theorem~13]{cages}.

\begin{figure}[!htbp]
\centering
\begin{tikzpicture}[x=1cm,y=1cm,
  pt/.style={circle,fill=white,draw=black,inner sep=1.8pt,line width=.5pt},
  textlabel/.style={font=\footnotesize,inner sep=2pt},
  pair/.style={black,line width=1.6pt},line width=.55pt]
\foreach \i/\a/\b/\htext in {0/2/3/{h=12},1/4/3/{h=13},2/{k+1}/k/{h\ge14}}{
 \begin{scope}[xshift={\i*5.2cm}]
  \coordinate (L) at (-1.66,0);
  \coordinate (A) at (-.69,-.65);
  \coordinate (B) at (-.69,.65);
  \coordinate (C) at (.69,.65);
  \coordinate (D) at (.69,-.65);
  \coordinate (R) at (1.66,0);
  \draw (L)--(A)--(B)--cycle (R)--(C)--(D)--cycle;
  \ifnum\i=0
    \draw (A)--(D) (B)--(C);
    \draw[pair] (L)--(A) (B)--(D) (C)--(R);
  \fi
  \ifnum\i=1
    \draw[pair] (L)--(A) (B)--(C) (D)--(R);
  \fi
  \foreach \p in {L,A,B,C,D,R} \node[pt] at (\p) {};
  \node[textlabel,above=3pt] at (L) {\(z_L\)};
  \node[textlabel,above=3pt] at (R) {\(z_R\)};
  \node[textlabel,below=3pt] at (A) {\(v_0\)};
  \node[textlabel,above=3pt] at (B) {\(v_1\)};
  \node[textlabel,above=3pt] at (C) {\(v_{\b}\)};
  \node[textlabel,below=3pt] at (D) {\(v_{\a}\)};
  \node[font=\small] at (0,-1.41) {\(\htext\)};
 \end{scope}}
\end{tikzpicture}
\caption{The subgraph induced by the six vertices of degree six.
Heavy edges give a perfect matching in each of the two short strips.
For \(h\ge14\) the two triangles are disjoint components.}\label{fig:pairs}
\end{figure}
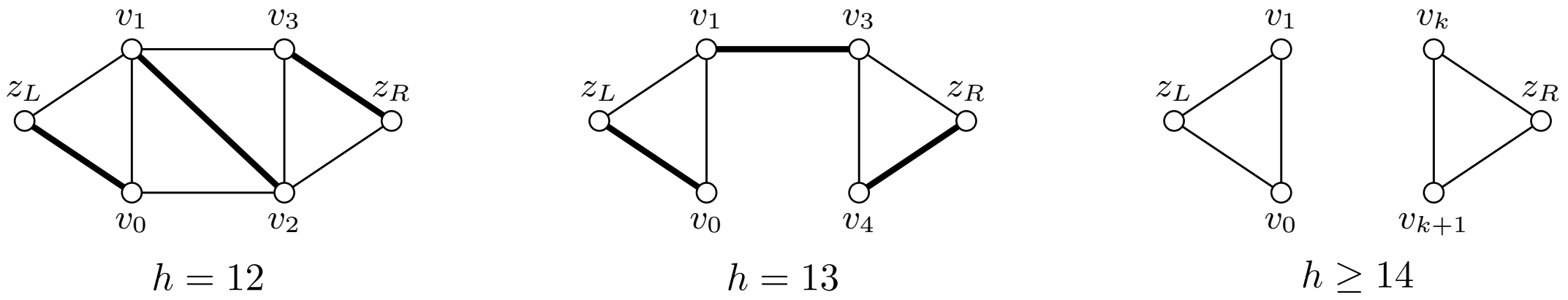

To obtain degree set \(\{5,h\}\) from \(T\) while keeping
\(\deg_T(w)=h\), we must delete exactly one edge at each of the six
vertices of degree six and none at any other vertex. Thus the
required edges form a perfect matching on these six vertices
(Figure~\ref{fig:pairs}).

\begin{corollary}\label{cor:degrees}
In the dual of a smallest three-connected \(h\)-disk-fullerene,
\(h\ge12\), the six vertices of degree six induce a graph with a
perfect matching if and only if \(h=12\) or \(13\).

For every integer \(m\ge12\) there is a connected simple planar
graph of girth three with one vertex of degree \(m\) and all others
of degree five. Its order is \(m+13\) for \(m=12,13\) and \(m+15\)
for \(m\ge14\).
\end{corollary}

\begin{proof}
Let \(k=h-10\) and let \(z_L,z_R\) be the two degree-six rim
vertices. The triples \(\{z_L,v_0,v_1\}\) and \(\{z_R,v_k,v_{k+1}\}\)
each span a triangle. Since each triple has odd size, a perfect
matching must use an edge between them. Neither rim vertex has
a neighbor outside its end, and the two ends are disjoint. As the
remaining regions of the dissection are precisely the strip triangles,
such an edge must join \(v_i\), \(i\in\{0,1\}\), to \(v_j\),
\(j\in\{k,k+1\}\), in one of these triangles. Thus
\(k-1\le j-i\le2\). Conversely, for \(k=2,3\) the edges
\(z_Lv_0,v_1v_k,z_Rv_{k+1}\) form a perfect matching.

For \(m=12,13\) take \(h=m\) and delete this matching.
For \(m\ge14\) take \(h=m+2\) and delete \(z_Lv_0\) and
\(z_Rv_{k+1}\). The two remaining vertices of degree six,
\(v_1,v_k\), are nonadjacent but both are adjacent to \(w\).
Deleting \(wv_1,wv_k\) reduces the degree of \(w\) by two.
In either case the resulting spanning subgraph has order \(h+13\),
with \(w\) of degree \(m\) and every other vertex of degree five.

Every vertex of \(C\) remains adjacent to \(w\) except possibly
\(v_1,v_k\), which are still joined to \(w\) via \(v_0,v_{k+1}\),
respectively. Both wheels remain intact and attached to \(C\),
so the graph is connected and has girth three.
\end{proof}

For \(m\ge14\) this recovers the upper bound
of~\cite[Proposition~18]{cages}. For \(m=12,13\) the shorter strips
improve the bounds in~\cite[Theorem~13]{cages} from 26 and 28 to
25 and 26, respectively. In particular, the two 28-vertex graphs
described as cages for \(m=13\) after Proposition~18 are not minimal.

\clearpage
\section{Computational checks}
For \(12\le h\le100\), \texttt{replay.py} constructs the dual
triangulations from the face lists in Appendix~\ref{app:faces}.
It checks that the triangles are distinct and nondegenerate,
each edge belongs to two faces and each vertex link is a cycle.
In all 89 cases the complex is connected, has Euler characteristic
two and has degree sequence \((h,5^{h+6},6^6)\).

The script tests the matching criterion on these 89 duals. For
\(12\le m\le98\) it also verifies that the subgraphs obtained in
Corollary~\ref{cor:degrees} are connected, have the stated orders
and degrees, and contain a triangle. For \(m=12,13\) it gives the adjacency lists
of the 25- and 26-vertex examples.

For Table~\ref{tab:census}, we used \texttt{plantri}~5.8~\mbox{\cite{brinkmann-mckay-five,plantri}}
to generate all 456,957 simple sphere triangulations of minimum
degree at least five on 18 through 27 vertices. The script checks
the totals at each order and filters the triangulations by degree
sequence. Since the dual has \(h+s+7\) vertices, this range covers
every entry in the table.

\begin{table}[!htbp]
\centering\small
\caption{Number of isomorphism classes with dual degree sequence
\((h,5^{h+6},6^s)\), counting mirror images together.}\label{tab:census}
\smallskip
\begin{tabular}{@{}lrrrr@{}}
\toprule
Hexagons & \(h=11\) & \(h=12\) & \(h=13\) & \(h=14\)\\
\midrule
\(0\le s\le5\) (each) & 0 & 0 & 0 & 0\\
\(s=6\)             & 0 & 1 & 1 & 1\\
\bottomrule
\end{tabular}
\end{table}

\begingroup
\small
\paragraph{Data and acknowledgements.}
The Lean 4 companion~\cite{companion} indexes the proofs of
Theorem~\ref{thm:main} and Corollary~\ref{cor:degrees} by number and includes
the Python script and enumeration data. In the rotation system model
of spherical maps, the proof of Corollary~\ref{cor:degrees} exhibits
each graph as a connected subgraph of a spherical dual.
We thank the members of The Kai Project for helpful discussions.

\paragraph{Declaration of generative AI use.}
The authors directed the research, developed the mathematical arguments, and prepared and revised the manuscript.
OpenAI Codex (GPT 6 Astra) was used to discuss proof strategies, organize bibliographic information, check calculations, and improve exposition and readability.
All cited sources, calculations, statements, and proofs were independently verified by the authors, who take full responsibility for the manuscript.
\endgroup

\appendix
\section{Face lists for the extremal construction}\label{app:faces}
In Figure~\ref{fig:end}, the boundary vertices in cyclic order are
\(b_0=x\), \(b_1=y\), \(b_2,\ldots,b_5\). Write \(c\) for the wheel center
and \(r_i\) for the rim vertex on the triangle at \(b_i b_{i+1}\),
\(0\le i<5\). Rim subscripts are taken modulo five.

\begin{table}[!htbp]
\centering\small
\caption{The sixteen faces of the end marked at \(b_0b_1\),
listed as unordered triples.}\label{tab:end-faces}
\smallskip
\begin{tabular}{@{}lll@{}}
\toprule
Location & Vertex triple & Index\\
\midrule
At the center       & \(c, r_i, r_{i+1}\)       & \(0\le i<5\)\\
Outside a rim edge  & \(r_i, r_{i+1}, b_{i+1}\) & \(0\le i<5\)\\
At a boundary edge  & \(r_i, b_i, b_{i+1}\)     & \(0\le i<5\)\\
At \(b_5b_0\)       & \(r_0,b_5,b_0\)           & \\
\bottomrule
\end{tabular}
\end{table}

Take two disjoint copies of Table~\ref{tab:end-faces} and a strip of
\(k=h-10\) triangles \(v_i v_{i+1}v_{i+2}\), \(0\le i<k\).
Identify \((b_0,b_1)\) with \((v_1,v_0)\) at one end and with
\((v_k,v_{k+1})\) at the other. The boundary edges are those in
exactly one triple. Cone these edges to a new vertex \(w\).
The sphere has \(16+16+k+h=2h+22\) faces.

\end{document}